\documentclass[12pt,reqno]{amsart}
\usepackage{amsfonts}
\usepackage{hyperref}
\usepackage{amssymb}
\usepackage{amsmath}
\usepackage{amsthm}
\usepackage{enumerate}
\usepackage{graphicx}
\usepackage{color}
\usepackage{cite}
\usepackage{mathtools}
\makeatletter
\@namedef{subjclassname@2020}{\textup{2020} Mathematics Subject Classification}
\makeatother

\theoremstyle{plain}
\newtheorem{defi}{Definition}[section]
\newtheorem{theo}[defi]{Theorem}
\newtheorem{coro}[defi]{Corollary}

\newtheorem{exam}[defi]{Example}
\newtheorem{propo}[defi]{Proposition}

\theoremstyle{definition}
\newtheorem{re}[defi]{Remark}

\newcommand{\tightpmod}[1]{\allowbreak\mkern 2mu (\textup{mod}\ #1)}

\numberwithin{equation}{section}

\begin{document}

\title[A Non-spectrality Criterion Based on Zeros of the Fourier Transform]
{A Non-spectrality Criterion Based on Zeros of the Fourier Transform and Its Applications}

\author{Jing-Cheng Liu}
\author{{Hai-Xia Zhou}$^{~\mathbf{*}}$}

\address{Key Laboratory of Computing and Stochastic Mathematics (Ministry of Education),
School of Mathematics and Statistics, Hunan Normal University, Changsha, Hunan 410081, P.
R. China}
\email{jcliu@hunnu.edu.cn}
\email{haixiazhou0305@163.com}

\date {}
\thanks{The research is supported in part by the Hunan Provincial NSF (No. 2024JJ3023)\\
$^*$Corresponding author.}

\begin{abstract}
Let $\{A_k\}_{k=1}^\infty\subset M_{s}(\mathbb{R})$ be a sequence of expanding matrices and $\{D_k\}_{k=1}^\infty$ a sequence of finite digit sets in $\mathbb{Z}^s$. In this paper, we consider a Borel probability measure $\mu_{A_n,D_n}$ formed via infinite convolution given by
\[
\mu_{A_n,D_n} = \delta_{A_1^{-1}D_1} * \delta_{(A_2A_1)^{-1}D_2} * \delta_{(A_3A_2A_1)^{-1}D_3} * \cdots.
\]
We establish a necessary condition for spectrality in terms of the Fourier zero sets of the convolution factors. It yields a non-spectrality criterion that can be checked directly from the expanding matrices and digit sets. As a main application, we characterize the spectrality of
one-dimensional self-similar measures generated by  contraction ratio $\rho\in(0,1)$ and two-segment consecutive digit sets $D\subset\mathbb{Z}$ with unequal segment lengths. Moreover, we show that if a self-similar measure generated by a two-segment consecutive digit set $D$ is spectral, then $D$ tiles $\mathbb{Z}$ by translations. This is analogous to \L{}aba's result that a spectral union of two intervals tiles $\mathbb{R}$ by translations \cite{L2001}.
\end{abstract}
\maketitle

\section{Introduction}
Let $\mu$ be a Borel probability measure on $\mathbb{R}^{s}$. We call $\mu$ a $\textit{spectral measure}$ if there exists a countable subset $\Lambda\subset\mathbb{R}^{s}$ such that the family of exponential functions
\[
\{e^{-2\pi i\langle\lambda,x\rangle}:\lambda\in\Lambda\}
\]
forms an orthonormal basis in $L^{2}(\mu)$. The set $\Lambda$ is called a $\textit{spectrum}$ of $\mu$. If a spectral measure $\mu$ is the Lebesgue measure on a measurable set $\Omega\subset\mathbb{R}^s$, then we say that $\Omega$ is a $\textit{spectral set}$. The spectrality of measures is a fundamental question in harmonic analysis, which was first studied by Fuglede for the normalized Lebesgue measures on measurable sets in \cite{B1974}. He conjectured that $\Omega$ is a spectral set if and only if  $\Omega$ tiles $\mathbb{R}^{s}$ by translations. We say that  $\Omega$ is a $\textit{translational tile}$ if there exists a discrete set $\mathcal{T}\subset\mathbb{R}^{s}$ such that
\begin{displaymath}
\mathbb{R}^{s}=\bigcup_{t\in \mathcal{T}}(\Omega+t)\quad \text{and} \quad \mathcal{L}\bigl((\Omega+t_1)\cap(\Omega+t_2)\bigr)=0\ \text{for\ all}\ t_1\neq t_2\in \mathcal{T},
\end{displaymath}
where $\mathcal{L}(\cdot)$ denotes the Lebesgue measure.
Although both directions of Fuglede's conjecture have been disproved in dimensions $d\ge 3$ \cite{MM2006,MM06,M2005,T2004}, the connection between spectrality and tiling still attracts substantial research interest, with positive results established under structural restrictions on sets\cite{IKT2003,L2001}. Beyond the original set-tiling framework, this conjecture has motivated numerous new research problems. Among these, a major advance was the discovery that singular fractal measures can also be spectral.\par

In 1998, Jorgensen and Pedersen \cite{JP1998} widened the scope of Fuglede's conjecture and discovered that the standard middle-fourth Cantor measure $\mu_{4^{-1},\{0,2\}}$ is a spectral measure. It is the first non-atomic singular spectral measure. From then on, the spectrality and non-spectrality of various singular fractal measures, such as self-affine measures and Cantor-Moran measures, have been extensively studied; see \cite{AFL2019,AHL2015,AW2021,D2012,DHL2014,DHL2019,DL2017,LW2002,LDL2017,LWZ2026} and references therein for details.\par

Most of such fractal measures admit a representation as an infinite convolution of uniform discrete Dirac measures. This convolution structure provides a unified framework. A famous example of infinite convolutions is the $\textit{infinite Bernoulli}$ $\textit{convolution}$
\[
\mu_{\rho}=\delta_{\pm\rho}*\delta_{\pm\rho^{2}}*\dots*\delta_{\pm \rho^{n}}*\dots
\]
with $\rho\in(0,1)$. The measure $\mu_{\rho}$ can also be seen as the distribution of $\sum_{n=1}^{\infty}\pm\rho^{n}$ where the signs are chosen independently with probability $1/2$. Infinite Bernoulli convolutions have been studied since $1930$s and renewed in the $1980$s. They have surprising connections with harmonic analysis, number theory and fractal geometry. In 2008, Hu and Lau initiated the study of the spectrality of infinite Bernoulli convolutions \cite{HL2008}. Later, Dai\cite{D2012} showed that $\mu_{\rho}$ is a spectral measure if and only if $\rho=1/(2q)$ for some positive integer $q$, and Dai, He, and Lau \cite{DHL2014} generalized it to the $N$-Bernoulli convolution.\par
The spectrality of the infinite convolution measures based on Hadamard triples (see Definition \ref{Df2.3}) was first investigated by Strichartz \cite{S2000}. Since then, the following spectral problem for infinite convolution measures has been widely studied: for a sequence of Hadamard triples $\{(R_n,B_n,L_n)\}_{n=1}^\infty$, determine under what assumptions the associated infinite convolution measure
\[
\mu = \delta_{R_1^{-1}B_1} * \delta_{(R_2R_1)^{-1}B_2} * \cdots * \delta_{(R_n\cdots R_2R_1)^{-1}B_n} * \cdots
\]
is spectral. Many partial positive results on this question have been obtained \cite{AFL2019,AHL2015,DHL2019,DL2017,LW2002}. If all Hadamard triples $(R_n,B_n,L_n)=(R,B,L)$, then the infinite convolution measure reduces to a self-affine measure. Dutkay, Haussermann and Lai \cite{DHL2019} proved that the self-affine measure with equal weights generated by a Hadamard triple in $\mathbb R^s$ is a spectral measure, and this result for the one-dimensional case was proved by ~{\L}aba and Wang \cite{LW2002}.\par
In this paper, we establish a necessary condition for the spectrality of infinite convolution measures in terms of the Fourier zero sets of the convolution factors. The expanding matrices and digit sets may vary from level to level, and the result holds in arbitrary dimension. It yields a non-spectrality criterion that can be checked directly from these zero sets. As a main application, we characterize the spectrality of self-similar measures generated by digit sets consisting of two segments of consecutive integers with different cardinalities. To better illustrate our results, we introduce some related concepts in the following.

Let $\{A_n\}_{n\ge 1}\subset M_s(\mathbb{R})$ be a sequence of expanding matrices, and let $\{D_n\}_{n\ge 1}$ be a sequence of finite digit sets in $\mathbb Z^s$. For a finite subset $E\subset\mathbb{R}^{s}$, we define $\delta_{E}=\frac{1}{\#E}\sum_{e\in E}\delta_e$, where $\#E$ denotes the cardinality of $E$ and $\delta_e$ is the Dirac point mass measure at $e$. Write
\begin{equation}
\mu_{n} =\delta_{A_1^{-1}D_1}*\delta_{(A_2A_1)^{-1}D_2}*\dots* \delta_{(A_n\cdots A_2 A_1)^{-1}D_n}.
\end{equation}
We say that $\mu_{n}$ converges weakly to $\mu_{A_n,D_n}$ if
\[
\lim_{n\rightarrow\infty}\int fd\mu_{n}=\int fd\mu_{A_n,D_n}
\]
for all $f\in C_{b}(\mathbb{R}^{s})$, where $C_{b}(\mathbb{R}^{s})$ denotes the set of all bounded continuous functions on $\mathbb{R}^{s}$. If $\mu_{n}$ converges weakly, we denote its limit by
 \begin{equation}\label{1.2}
\mu_{A_n,D_n}=\delta_{A_1^{-1}D_1}*\delta_{(A_2A_1)^{-1}D_2}*\delta_{(A_3A_2A_1)^{-1}D_3}*\dots
\end{equation}
One may consult the work \cite{LMW2022} for discussions on the convergence criterion. The classical self-affine measure $\mu_{A,D}$ associated with the iterated function system
$\{f_d(x)=A^{-1}(x+d)\}_{d\in D}$ is a special case of the infinite convolution measure
$\mu_{A_n,D_n}$ defined in \eqref{1.2}, corresponding to constant expanding matrices $A_n\equiv A$ and constant digit sets $D_n\equiv D$ for all $n$, i.e.,
\begin{equation}\label{1.3}
\mu_{A,D}=\delta_{A^{-1}D}*\delta_{A^{-2}D}*\delta_{A^{-3}D}*\dots
\end{equation}

The following theorem gives a lower bound on the number of new Fourier zero classes at each level. Throughout this paper, we write $\mathbb{N}:=\{0,1,2,3,\dots\}$, $\mathbb{N}^*:=\{1,2,\dots\}$ and normalize each spectrum $\Lambda$ so that $0\in\Lambda$.

\begin{theo}\label{th1.1}
Let $\mu_{A_n,D_n}$ be the Borel probability measure on $\mathbb{R}^s$ defined by \eqref{1.2}. If $\mu_{A_n,D_n}$ is a spectral measure with a spectrum $\Lambda$, then for every  $n\in\mathbb{N}^*$
\[
\#\biggl(
 \Bigl( \bigl(A_n\cdots A_2A_{1}\bigr)^{-T}
\Bigl(\Lambda_{n} \setminus \bigcup_{i=1}^{n-1}\Lambda_i\Bigr)\Bigr)
\tightpmod{\mathbb{Z}^s}
\biggr)
\geq \#D_{n} - 1,
\]
where $\Lambda_n:=\Lambda\cap\bigl(A_n\cdots A_2A_1\bigr)^{T}\mathcal{Z}(\widehat{\delta}_{D_{n}})$ and $\bigl(A_n\cdots A_2A_1\bigr)^{-T} := \Bigl(\bigl(A_n\cdots A_2A_1\bigr)^T\Bigr)^{-1}$.
\end{theo}
For each $n\in\mathbb{N}^*$, let
\[
\Lambda_n':=(A_n\cdots A_1)^T\mathcal{Z}(\widehat{\delta}_{D_n}).
\]
Since $\Lambda_i=\Lambda\cap\Lambda_i'$ for each $i$, we have
\[
\Lambda_n\setminus\bigcup_{i=1}^{n-1}\Lambda_i
=
\Lambda\cap\left(\Lambda_n'\setminus
\bigcup_{i=1}^{n-1}\Lambda_i'\right).
\]
Theorem \ref{th1.1} therefore yields the following nonspectrality criterion.

\begin{coro}\label{co1.2}
Let $\mu_{A_n,D_n}$ be the Borel probability measure on $\mathbb{R}^s$ defined by \eqref{1.2}. If there exists $n_0\in\mathbb{N}^*$ such that
\[
\#\biggl(
\Bigl((A_{n_0}\cdots A_1)^{-T}
\Bigl(\Lambda_{n_0}'\setminus\bigcup_{i=1}^{n_0-1}\Lambda_i'\Bigr)\Bigr)
\tightpmod{\mathbb{Z}^s}
\biggr)\le\#D_{n_0}-2,
\]
then $\mu_{A_n,D_n}$ is not a spectral measure.
\end{coro}

By the definition of $\Lambda_n'$,
\[
(A_n\cdots A_1)^{-T}
\Bigl(\Lambda_n'\setminus\bigcup_{i=1}^{n-1}\Lambda_i'\Bigr)
\subseteq \mathcal{Z}(\widehat{\delta}_{D_n}).
\]
Thus the number of zero classes of a single digit mask gives an upper bound on the count in Corollary \ref{co1.2}. This yields the following corollary.

\begin{coro}\label{co1.3}
Let $\mu_{A_n,D_n}$ be the Borel probability measure on $\mathbb{R}^s$ defined by \eqref{1.2}. If there exists $n_0\in\mathbb{N}^*$ such that
\[
\#\bigl(\mathcal{Z}(\widehat{\delta}_{D_{n_0}}) \tightpmod{ \mathbb{Z}^s} \bigl)
\le \#D_{n_0} - 2,
\]
then $\mu_{A_n,D_n}$ is not a spectral measure.
\end{coro}

Based on Theorem \ref{th1.1} and its corollaries, we obtain a necessary and sufficient condition for the spectrality of self-similar measures on $\mathbb R$ generated by two-segment consecutive digit sets with $N_1\neq N_2$. Note that a $\textit{two-segment consecutive digit set}$ is a set of the form
\[
D=\{0,1,\dots,N_1-1\}\cup\{N_1+M,N_1+M+1,\dots,N_1+M+N_2-1\},
\]
where $N_1,N_2,M\in\mathbb{N}^{*}$. Here one or both segments are allowed to be singletons, i.e., the cases $N_1=1$ or $N_2=1$ are included. When $N_1 = N_2$, the set $D$ reduces to $\{0, 1, \ldots, N_1 - 1\} \oplus (N_1 + M)\{0, 1\}$, which was investigated in reference \cite{LWZ2026}.
The results are documented below for convenient reference.
\begin{theo}\cite{LWZ2026}\label{th1.4}
Let $\mu_{\rho^{-1},D}$ be the self-similar measure defined by \eqref{1.3}, where $0<\rho<1$ and $D = \{0,1,\dots,N-1\}\oplus m\{0,1,\dots,L-1\}$ with $N,L\geq 2, m\in \mathbb{N}^{*}$ and $m\ge N$. Then $\mu_{\rho^{-1},D}$ is a spectral measure if and only if $\rho^{-1} = p \in \mathbb{N}$ satisfies
\[
N \mid p,\quad L \mid p,\quad \text{and} \quad N \mid  \frac{m}{\gcd(m, p^d)},
\]
where
\[
d = \max\left\{ i \in \mathbb{N} : \gcd\left( \frac{mL}{\gcd(mL, p^i)}, L \right) \neq 1 \right\}.
\]
\end{theo}
When $N=1$ or $L=1$, the spectrality of $\mu_{\rho^{-1},D}$ follows directly from the results of Dai, He and Lau \cite{DHL2014}. Combining Theorem \ref{th1.4} for $N_1=N_2\ge 2$, the results in \cite{DHL2014} for the degenerate case $N_1=N_2=1$, and our forthcoming Theorem \ref{th1.5} for $N_1\neq N_2$, these results fully resolve the spectrality problem for two-segment consecutive digit sets.
\begin{theo}\label{th1.5}
Let $N_1, N_2, M\in \mathbb N^*$ with $N_1\neq N_2$ and $0<\rho<1$.
Define $D$ as a two-segment consecutive digit set given by
\[
D=\{0,1,\dots,N_1-1\}\cup\{N_1+M,N_1+M+1,\dots,N_1+M+N_2-1\}.
\]
Let $\mu_{\rho^{-1},D}$ be the self-similar measure defined by \eqref{1.3}.
Then $\mu_{\rho^{-1},D}$ is a spectral measure if and only if
\[
(N_1+N_2)\mid M \quad \text{and} \quad (N_1+N_2)\mid \rho^{-1}.
\]
\end{theo}
From Theorem \ref{th1.4}, we deduce that if $\mu_{\rho^{-1},D}$ is a spectral measure, then $N\mid \frac{m}{\gcd(m,p^d)}$, and hence $N\mid m$. Theorem \ref{th1.5} provides the counterpart divisibility constraint for digit sets with $N_1\neq N_2$, namely $(N_1+N_2)\mid M$. For the families considered in Theorem \ref{th1.4} and \ref{th1.5}, together with the degenerate case $N_1=N_2=1$ from \cite{DHL2014}, spectrality yields divisibility conditions guaranteeing that the digit set tiles $\mathbb Z$.

\begin{theo}\label{th1.6}
Let $N_1,N_2,M\in \mathbb N^*$ and $0<\rho<1$. Define $D$ as the two-segment consecutive digit set given by
\[
D=\{0,1,\dots,N_1-1\}\cup\{N_1+M,N_1+M+1,\dots,N_1+M+N_2-1\}.
\]
Let $\mu_{\rho^{-1},D}$ be the self-similar measure defined by \eqref{1.3}.
If $\mu_{\rho^{-1},D}$ is a spectral measure, then $D$ tiles $\mathbb{Z}$ by translations.
\end{theo}

\paragraph*{\textbf{Comparison with \L{}aba's work\cite{L2001}}.}
\begin{enumerate}
\item ~{\L}aba proved that for a union of two disjoint intervals in $\mathbb{R}$, spectrality is equivalent to tiling. After normalization, such a set has the form
\[
\Omega = (0, r) \cup (a, a+1-r), \quad 0 < r \leq \frac{1}{2}, \quad a \geq r,
\]
and the necessary and sufficient conditions for spectrality are as follows:
\begin{itemize}
\item if $r = 1/2$, the gap $a-r$ is a multiple of $1/2$;
\item if $r \neq 1/2$, the gap $a-r$ is an integer.
\end{itemize}

\item Theorem \ref{th1.6} establishes a discrete analogue for two-segment consecutive digit sets:
\begin{itemize}
\item if $N_1 = N_2$, the gap $M$ is a multiple of $N_1$;
\item if $N_1 \neq N_2$, the gap $M$ is a multiple of $N_1+N_2$.
\end{itemize}

\item In both settings, spectrality implies divisibility of the gap by the single block length in the symmetric case, and by the total length in the asymmetric case, which in turn yields tiling.
\end{enumerate}

The rest of this paper is organized as follows. In section 2, we provide some basic definitions and preliminaries concerning measures. In section 3, we prove Theorem \ref{th1.1}. In section 4, we present the proof of Theorem \ref{th1.5} and Theorem \ref{th1.6}. In Section 5, we present several concrete high-dimensional examples together with application under the framework of Corollary \ref{co1.2} and Corollary \ref{co1.3}.

\section{Preliminary}
In this section, we collect some basic definitions and auxiliary facts needed throughout the proofs. Assume that $\mu$ is a Borel probability measure on $\mathbb{R}^{s}$. The Fourier transform of $\mu$ is defined as
\[
\widehat{\mu}(\xi)=\int_{\mathbb{R}^{s}}e^{-2\pi i\langle \xi,x\rangle}d\mu(x),\quad \xi\in\mathbb{R}^{s}.
\]
By direct calculations, the Fourier transform of the measure $\mu_{A_n,D_n}$ in \eqref{1.2} is as follows:
\begin{equation}\label{2.1}
\widehat{\mu}_{A_n,D_n}(\xi)=\prod_{n=1}^{\infty}\widehat{\delta}_{(A_n\dots A_2A_1)^{-1}D_n}(\xi)=\prod_{n=1}^{\infty}m_{D_n}((A_n\dots A_2 A_1)^{-T}\xi),
\end{equation}
where $m_{D_n}(x)=\frac{1}{\# D_n}\sum_{d\in D_n}e^{-2\pi i\langle d,x\rangle}, x\in\mathbb{R}^{s}$. We denote $\mathcal{Z}(f)=\{x:f(x)=0\}$ as the zero set of function $f$, then it is easy to know
\begin{equation}\label{2.2}
\mathcal{Z}(\widehat{\mu}_{A_n,D_n})=\bigcup_{n=1}^{\infty}(A_n\dots A_2A_1)^{T}\mathcal{Z}(m_{D_n}).
\end{equation}
A countable set $\Lambda\subset\mathbb{R}^{s}$ is called an $\textit{orthogonal set}$ (or $\textit{spectrum}$) of $\mu$ if $E(\Lambda):=\{e^{2\pi i\langle\lambda, x\rangle}\}$ forms an orthogonal set (or orthogonal basis) for $L^{2}(\mu)$. Furthermore, it is easily verified that $\Lambda$ is an orthogonal set of $\mu$ if and only if
\begin{equation}\label{2.3}
(\Lambda-\Lambda)\backslash\{0\}\subset \mathcal{Z}(\widehat{\mu}).
\end{equation}
We also say that $\Lambda$ is a \textit{bi-zero set} of $\mu$ if it satisfies \eqref{2.3}. Clearly if $\Lambda$ is a bi-zero set, so is $\Lambda - a$ for any $a \in \mathbb{R}^{s}$. For any $\xi \in \mathbb{R}^{s}$, let
\[
Q_{\Lambda}(\xi) := \sum_{\lambda \in \Lambda} |\widehat{\mu}(\xi + \lambda)|^2.
\]

The following criterion is a universal test for a set $\Lambda \subseteq \mathbb{R}^{s}$, which allows us to determine whether $\Lambda$ is an orthogonal set (a spectrum) of $\mu$ or not.

\begin{theo}\cite{JP1998}
Let $\Lambda \subseteq \mathbb{R}^s$ be a countable set. Then\\
(i) $\Lambda$ is a bi-zero set of $\mu$ if and only if $Q_{\Lambda}(x) \leq 1$ for all $x \in \mathbb{R}^s$.\\
(ii) $\Lambda$ is a spectrum of $\mu$ if and only if $Q_{\Lambda}(x) = 1$ for all $x \in \mathbb{R}^s$.
\end{theo}

In the one-dimensional case, An and Wang\cite{AW2021} established a necessary condition for the spectrality of self-similar measures under the assumption that the zero set of $\widehat{\delta}_D$ lies within a lattice.

\begin{theo}\cite{AW2021}\label{th2.2}
Let $\mu_{\rho^{-1},D}$ be the self-similar measure defined by \eqref{1.3}, where $0<\rho<1$ and $D\subset\mathbb R$ is a finite set. Suppose $\mathcal Z(\widehat{\delta}_D)$ is contained in a lattice set. If $\mu_{\rho^{-1},D}$ is a spectral measure, then $\rho^{-1}\in\mathbb N$.
\end{theo}

Strichartz \cite{S2000} introduced the notion of Hadamard triple, which plays an important role in the study of spectral measures.
\begin{defi}\label{Df2.3}
Let $R \in M_s(\mathbb{Z})$ be a $s\times s$ expanding matrix and $B,L \subset \mathbb{Z}^s$ be finite sets of integer vectors with $\#B=\#L\geq 2$.
We say that the system $(R,B,L)$ forms a $\textit{Hadamard triple}$ (or $(R,B)$ is an admissible pair) if the matrix
\[
H = \frac{1}{\sqrt{\# B}} \left( e^{2\pi i \langle R^{-1}b,l \rangle} \right)_{b\in B,\,l\in L}
\]
is unitary, i.e., $H^* H = I$, where $H^*$ means the transposed conjugate of $H$ and $I$ is the identity matrix.
\end{defi}

The following theorem shows that Hadamard triples always generate self-affine spectral measures. We shall apply this result to establish sufficient conditions for the spectrality of the self-similar measures $\mu_{\rho^{-1},D}$.
\begin{theo}\cite{DHL2019}\label{th2.4}
Let $(R,B,L)$ be a Hadamard triple. Then the self-affine measure $\mu_{R,B}$ is spectral.
\end{theo}

To apply Corollaries \ref{co1.2} and \ref{co1.3} to two-segment consecutive digit sets, we compute the zero set of the mask polynomial $m_D$.

\begin{propo}\label{pro2.5}
Let \( N_1, N_2,M\in \mathbb{N}^{*} \) with $N_1\neq N_2$. Define the digit set
\[
D = \{0, 1, \dots, N_1 - 1\} \cup \{N_1 + M, N_1 + M + 1, \dots, N_1 + M+ N_2 - 1\}.
\]
Denote
\[
q = \gcd(N_1, N_2), \quad S = N_1 + N_2,
\]
\[
 d_0= \gcd(M, S), \quad g = \gcd(N_1 + M, \bigl|N_1 - N_2\bigr|).
\]
Then
\[
\mathcal{Z}(m_D)=\mathcal{Z}(\widehat{\delta}_D) =X_1 \cup X_2 \cup X_3,
\]
where
\[
X_1 = \left\{ \frac{k}{q} + \mathbb{Z} \;\middle|\; k = 1, 2, \dots, q-1 \right\},
\]
\[
X_2 = \left\{ \frac{k}{d_0} + \mathbb{Z} \;\middle|\; k = 1, 2, \dots, d_0-1 \right\},
\]
and
\[
X_3 = \left\{ \frac{2k + 1}{2g} + \mathbb{Z} \;\middle|\; k = 0, 1, \dots, g - 1 \right\}.
\]
The set \(X_3 \neq \varnothing\) if and only if  \(\bigl|N_1 - N_2\bigr|/g\) is even.
\end{propo}

\begin{proof}
Since
\[
D = \{0,1,\dots, N_1-1\} \cup \{N_1+M, N_1+M+1, \dots, N_1+M+N_2-1\},
\]
we may write
\[
m_D(x) = \frac{1}{S} \left( \sum_{j=0}^{N_1-1} e^{-2\pi i j x}
+ \sum_{l=0}^{N_2-1} e^{-2\pi i (N_1+M+l)x} \right).
\]
Since \(m_D\) never vanishes on \(\mathbb{Z}\), $m_{D}(x)=0$ is equivalent to
\begin{equation}\label{2.4}
1 - z^{N_1} + z^{N_1 + M}(1 - z^{N_2}) = 0,
\quad z := e^{-2\pi i x}.
\end{equation}
It follows that
\[
1 - z^{N_1} = z^{N_1 + M}(z^{N_2} - 1).
\]
Taking absolute values and using \(|z| = 1\), we obtain $|1 - z^{N_1}| = |1 - z^{N_2}|$. Squaring both sides yields $z^{N_1} + z^{-N_1} = z^{N_2} + z^{-N_2}$, which factors as $(z^{N_1} - z^{N_2})(1 - z^{-(N_1+N_2)}) = 0$.
Since \(z^{S} \neq 0\), this is equivalent to
\begin{equation}\label{2.5}
(z^{N_1} - z^{N_2})(z^S - 1) = 0.
\end{equation}

\medskip
\noindent \textbf{Case 1:} If \(z^S = 1\), substituting this into \eqref{2.4}  yields
\[
1 - z^{N_1} = z^{N_1+M}(z^{N_2} - 1)
= z^M (1 - z^{N_1}),
\]
hence
\begin{equation}\label{2.6}
(1 - z^{N_1})(1 - z^M) = 0.
\end{equation}

If \(1 - z^{N_1} = 0\), then \(z^{N_1} = 1\). Together with \(z^S = 1\), we have
\[
z^{\gcd(N_1, S)} = 1.
\]
It is clear that $\gcd(N_1,S)=\gcd(N_1,N_2)=q$, so $z^{q}=1$. The case $k=0$ corresponds to integer points, which are not zeros, so we obtain precisely the set
\[
X_1 = \left\{ \frac{k}{q} + \mathbb{Z} \;\middle|\; k = 1, \dots, q-1 \right\}.
\]

If \(1 - z^M = 0\), then \(z^M = 1\). Together with \(z^S = 1\), this means \(z^{d_0} = 1\), where \(d_0 = \gcd(M, S)\). Then
\[
X_2 = \left\{ \frac{k}{d_0} + \mathbb{Z} \;\middle|\; k = 1, \dots, d_0 - 1 \right\}
\]
is contained in the zero set of $m_D(x)$.

\medskip
\noindent \textbf{Case 2:} If \(z^{N_1} = z^{N_2}\), set \(w = z^{N_1} = z^{N_2}\) and substitute into \eqref{2.4} to get
\begin{equation}\label{2.7}
1 - w + w z^M - w^2 z^M = (1 - w)(1 + w z^M) = 0.
\end{equation}

If \(w = 1\), then \(z^{N_1} = z^{N_2} = 1\),  which is equivalent to \(z^q = 1\).  This set is already contained in \(X_1\) above.

It remains to consider \(1 + w z^M = 0\), i.e.
\begin{equation}\label{2.8}
z^{N_1 + M} = -1.
\end{equation}
Moreover, from \(z^{N_1} = z^{N_2}\) we also have
\begin{equation}\label{2.9}
z^{|N_1 - N_2|} = 1.
\end{equation}
Let \(g = \gcd\bigl(\bigl|N_1 - N_2\bigr|, N_1 + M\bigr)\). By B\'ezout's identity, there exist integers \(a, b\) such that
\[
a\bigl|N_1 - N_2\bigr| + b(N_1 + M) = g.
\]
Using \eqref{2.8} and \eqref{2.9}, we compute
\[
z^g = z^{a|N_1 - N_2| + b(N_1 + M)}
= (z^{|N_1 - N_2|})^a (z^{N_1 + M})^b
= 1^a \cdot (-1)^b = (-1)^b.
\]
Thus $z^g=\pm 1$. Write $N_1+M=gu$ with $u\in\mathbb{Z}$. If $z^{g}=1$, then
\[
z^{N_1+M}=(z^g)^u=1,
\]
contradicting \eqref{2.8}. Hence $z^g=-1$, and consequently $(-1)^u=z^{N_1+M}=-1$, so $u$ must be odd.

With $z^g=-1$, the left-hand side of \eqref{2.9} becomes
\[
z^{|N_1-N_2|}=(z^g)^{|N_1-N_2|/g}=(-1)^{|N_1-N_2|/g}.
\]
Thus \eqref{2.9} is satisfied if and only if $ |N_1-N_2 |/g$ is even. In particular, if this condition fails, then no solutions exist.

Assume now that $|N_1-N_2|/g$ is even. Since $z^{g}=-1$, so $z$ is a $2g$-th root of unity with $z^g=-1$. Hence
\begin{equation}\label{2.10}
z = e^{2\pi i \frac{2k+1}{2g}}, \qquad k = 0, 1, \dots, g-1.
\end{equation}
Conversely, for any $z$ of the form \eqref{2.10}, we have $z^{g}=-1$. Since $u$ is odd, it follows that
\[
z^{N_1+M}=(z^g)^u=(-1)^u=-1,
\]
so \eqref{2.8} is automatically satisfied. Meanwhile, the evenness of $| N_1-N_2|/g$ ensures that
\[
z^{|N_1-N_2|}=(z^g)^{|N_1-N_2|/g}=(-1)^{|N_1-N_2|/g}=1,
\]
so \eqref{2.9} also holds. Thus every point in \eqref{2.10} is indeed a zero.

Therefore, the zeros arising from this case exist precisely when  \( |N_1 - N_2|/g \) is even, and they form the set
\[
X_3 = \left\{ \frac{2k + 1}{2g} + \mathbb{Z} \mid k = 0, 1, \dots, g - 1 \right\}.
\]
If this condition fails, then \( X_3 = \varnothing \).

Combining all the contributions from Case 1 and Case 2, we conclude that
\[
\mathcal{Z}(\widehat{\delta}_D) = X_1 \cup X_2 \cup X_3.
\]
This completes the proof.
\end{proof}

\section{The proof of Theorem \ref{th1.1}}
In this section, we prove Theorem \ref{th1.1} by contradiction, based on the explicit zero-set description of the Fourier transform derived in Section 2. The argument proceeds by counting unknowns and equations to obtain a nontrivial solution to a linear system associated with translated component measures, and then yields a contradiction via the identity theorem for real-analytic functions.

\begin{proof}[Proof of Theorem \ref{th1.1}]
Suppose $\mu_{A_n,D_n}$ is a spectral measure with spectrum $\Lambda$. Recall that \(\Lambda_n := \Lambda \cap (A_n\cdots A_2A_1)^T \mathcal{Z}(\widehat{\delta}_{D_n})\). Assume to the contrary that there exists \(n_0 \in \mathbb{N}^*\) such that
\[
N := \#\left((A_{n_0}\cdots A_2A_1)^{-T} \mathcal Z_{n_0}\tightpmod{ \mathbb{Z}^s} \right) \le \#D_{n_0} - 2,\quad \mathcal Z_{n_0} := \Lambda_{n_0} \setminus \bigcup_{n=1}^{n_0-1} \Lambda_n.
\]
Consider the homogeneous linear system in the unknowns $\{\xi_d\}_{d\in D_{n_0}}$:
\begin{equation}\label{3.1}
\sum_{d\in D_{n_0}} \xi_d e^{-2\pi i\langle d,c\rangle}=0,\quad \forall\, c\in T_0,
\end{equation}
where
\[
T_0:=\Big(\big(A_{n_0}\cdots A_2A_1\big)^{-T} \mathcal Z_{n_0}\tightpmod{\mathbb{Z}^s}\Big)\cup\{0\}.
\]
System \eqref{3.1} consists of $\#T_0 = N+1$ equations with $\#D_{n_0}$ unknowns. Since $N \le \#D_{n_0}-2$, we have
\[
\#D_{n_0} > N+1,
\]
i.e., the number of unknowns exceeds the number of equations.
By basic linear algebra, such a homogeneous system admits a nontrivial solution.
Hence there exists a nonzero tuple $\{\xi_d\}_{d\in D_{n_0}}$ satisfying equation \eqref{3.1}.

For each $d\in D_{n_0}$, we define the shifted probability measure $\nu_{d}=\delta_{(A_{n_0}\cdots A_2 A_1)^{-1}d}*\mu_{n_{0}}$, where $\mu_{n_{0}}=*_{n\neq n_0}\delta_{(A_{n}\cdots A_1)^{-1}D_{n}}$. By the convolution relation of $\mu_{A_n,D_n}$, we have the representation:
\[
\mu_{A_n,D_n}=\frac{1}{\#D_{n_0}}\sum_{d\in D_{n_0}}\nu_{d}.
\]
Since each $\nu_{d}$ is a positive probability measure, for any Borel set $E\subset\mathbb{R}^s$, we have $\mu_{A_n,D_n}(E)\geq \frac{1}{\#D_{n_0}}\nu_{d}(E)$. This implies that each sub-measure $\nu_{d}$ is absolutely continuous with respect to $\mu_{A_n,D_n}$, denoted by $\nu_{d}\ll\mu_{A_n,D_n}$.\par
By the Radon-Nikodym theorem, there exists a density function $h_{d} = \frac{d\nu_{d}}{d\mu_{A_n,D_n}} \in L^1(\mu_{A_n,D_n})$ such that $0 \leq h_{d}(x) \leq \#D_{n_0}$ holds for $\mu_{A_n,D_n}$-almost every $x \in \mathbb{R}^s$. We then define the function $F(x)$:
\[
F(x) = \frac{1}{\#D_{n_0}}\sum_{d\in D_{n_0}}\xi_dh_{d}(x).
\]
As $0 \leq h_{d}(x) \leq \#D_{n_0}$ almost everywhere, it follows immediately that $|F(x)| \leq \sum_{d\in D_{n_0}}\vert \xi_d\vert$ for $\mu_{A_n,D_n}$-almost all $x$. Therefore, $\int_{\mathbb{R}^s} |F(x)|^2 d\mu_{A_n,D_n}(x) < \infty$, which ensures that $F \in L^2(\mu_{A_n,D_n})$. \par
We now compute the inner product of $F$ with the exponential function $e_\lambda(x) = e^{2\pi i \langle\lambda, x\rangle}$. Using the definition of the Radon-Nikodym derivative, we rewrite the integral with respect to $\mu_{A_n,D_n}$ as an integral with respect to each shifted measure $\nu_{d}$:
\[
\begin{aligned}
\langle F, e_\lambda \rangle_{L^2(\mu_{A_n,D_n})}
&= \int_{\mathbb{R}^s} F(x) e^{-2\pi i \langle\lambda, x\rangle} d\mu_{A_n,D_n}(x) \\
&= \frac{1}{\#D_{n_0}}\sum_{d\in D_{n_0}} \xi_d\int_{\mathbb{R}^s} e^{-2\pi i \langle\lambda, x\rangle} h_{d}(x) d\mu_{A_n,D_n}(x) \\
&= \frac{1}{\#D_{n_0}}\sum_{d\in D_{n_0}} \xi_d\int_{\mathbb{R}^s} e^{-2\pi i \langle\lambda, x\rangle} d\nu_{d}(x)
\end{aligned}
\]
By definition, $\nu_{d}=\delta_{(A_{n_0}\cdots A_2 A_1 )^{-1}d}*\mu_{n_{0}}$, where $\mu_{n_{0}}=*_{n\neq n_0}\delta_{(A_{n}\cdots A_1)^{-1}D_{n}}$. The integrals above are exactly the Fourier transforms of these measures evaluated at $\lambda$. Applying the translation property of the Fourier transform, we obtain:
\begin{equation}\label{3.2}
\langle F, e_\lambda \rangle_{L^2(\mu_{A_n,D_n})}
= \frac{1}{\#D_{n_0}}\sum_{d\in D_{n_0}}\xi_de^{-2\pi i \langle (A_{n_0}\cdots A_2A_1)^{-1}d,\lambda\rangle}\widehat{\mu}_{n_0}(\lambda)
\end{equation}

Recall that $\mu_{n_0}$ is defined by an infinite convolution. Taking the Fourier transform of both sides yields the infinite product expansion:
\[
\widehat{\mu}_{n_0}(\lambda) = \prod_{n\neq n_0}\widehat{\delta}_{D_n}((A_{n}\cdots A_2 A_1)^{-T}\lambda).
\]

Substituting this expansion into \eqref{3.2}, we obtain:
\[
\langle F, e_\lambda \rangle_{L^2(\mu_{A_n,D_n})}
= \frac{1}{\#D_{n_0}}\left( \sum_{d\in D_{n_0}}\xi_de^{-2\pi i \langle (A_{n_0}\cdots A_2 A_1)^{-1}d,\lambda\rangle}\right) \prod_{n\neq n_0}\widehat{\delta}_{D_n}\bigl((A_{n}\cdots A_2 A_1)^{-T}\lambda\bigr).
\]
By \eqref{2.2} and \eqref{2.3}, $\Lambda\subset\bigcup_{n=1}^{\infty}(A_n\cdots A_2 A_1 )^{T}\mathcal{Z}(m_{D_{n}})\cup\{0\}$.
If \(\lambda \in\mathcal{Z}_{n_0}\cup\{0\}\), then
\[
\sum_{d\in D_{n_0}} \xi_d e^{-2\pi i\langle (A_{n_0}\cdots A_2 A_1 )^{-1}d,\lambda\rangle}=\sum_{d\in D_{n_0}} \xi_d e^{-2\pi i\langle d,(A_{n_0}\cdots A_2A_1)^{-T}\lambda\rangle}=0,
\]
since the coefficients $\{\xi_d\}_{d\in D_{n_0}}$ satisfy the system \eqref{3.1} and $e^{-2\pi i\langle d,x\rangle}$ is $\mathbb Z^s$-periodic.
 If \(\lambda\in\bigcup_{n\neq n_0}(A_n\cdots A_2A_1)^{T}\mathcal{Z}(m_{D_{n}})\), then the infinite product in the expression equals zero and the whole product is zero.
Thus
\[
\langle F,e_{\lambda}\rangle_{L^2(\mu_{A_n,D_n})} =0\quad\text{for every }\lambda\in\Lambda.
\]
It means that $\sum_{\lambda\in\Lambda}\left|\langle F,e_\lambda\rangle\right|_{L^2(\mu_{A_n,D_n})}^2 = 0$. Then $F(x) = 0$ for $\mu_{A_n,D_n}$-almost every $x$. By the definition of $F$, we have
\[
\sum_{d\in D_{n_0}} \xi_d h_d(x) = 0,\quad \mu_{A_{n},D_n}\text{-a.e.}
\]
Consequently, for any Borel set $E \subset \mathbb R^s$, integrating termwise with respect to the measure $\mu_{A_n,D_n}$ yields
\[
\sum_{d\in D_{n_0}} \xi_d \int_E h_d(x)\,d\mu_{A_n,D_n}(x) = 0.
\]
Recall that $\nu_{d}(E) = \int_E h_d(x)\,d\mu_{A_n,D_n}(x)$, so the above identity can be rewritten as a linear combination of the measures $\nu_{d}$:
\[
\sum_{d\in D_{n_0}} \xi_d \nu_{d} = 0.
\]
Substituting the convolution representation $\nu_{d} = \delta_{(A_{n_0}\cdots A_2 A_1)^{-1}d} * \mu_{n_0}$, we arrive at
\[
\left(\sum_{d\in D_{n_0}} \xi_d \delta_{(A_{n_0}\cdots A_2 A_1)^{-1}d}\right) * \mu_{n_0} = 0.
\]
Take the Fourier transform of both sides, and use the convolution formula $\widehat{\sigma*\tau}(\lambda) = \widehat{\sigma}(\lambda)\widehat{\tau}(\lambda)$ and $\widehat{\delta_a}(\lambda)=e^{-2\pi i \langle a, \lambda\rangle}$:
\begin{equation}\label{3.3}
\left(\sum_{d\in D_{n_0}} \xi_d e^{-2\pi i \langle(A_{n_0}\cdots A_2 A_1)^{-1} d, \lambda\rangle}\right)\widehat{\mu}_{n_0}(\lambda) = 0,\quad \forall\lambda\in\mathbb R^s.
\end{equation}

Since $\mu_{n_0}$ is a probability measure, its Fourier transform $\widehat{\mu}_{n_0}(\lambda)$ is uniformly continuous on $\mathbb R^s$, and $\widehat{\mu}_{n_0}(0)=\int_{\mathbb R^s}1\,d\mu_{n_0}=1$. By continuity, there exists $\epsilon>0$ such that $\widehat{\mu}_{n_0}(\lambda)\neq 0$ for all $\lambda\in(-\epsilon,\epsilon)^s$.

The linear algebra argument above guarantees the existence of a nonzero coefficient vector $(\xi_d)_{d\in D_{n_0}}$ satisfying \eqref{3.1}.
Define
\[
P(\lambda) = \sum_{d\in D_{n_0}} \xi_d e^{-2\pi i \langle (A_{n_0}\cdots A_2 A_1 )^{-1}d,\lambda\rangle}.
\]
The function $P:\mathbb{R}^s\to\mathbb{C}$ is real-analytic. Since the exponentials defining $P$ have distinct frequencies and the coefficients $\xi_d$ are not all zero, $P\not\equiv 0$ on $\mathbb{R}^s$. By the uniqueness theorem for real-analytic functions, a nonzero real-analytic function cannot vanish identically on any nonempty open set. As $(-\epsilon,\epsilon)^s$ is an open subset of $\mathbb{R}^s$, there exists $\lambda_0\in(-\epsilon,\epsilon)^s$ satisfying $P(\lambda_0)\neq 0$. For this $\lambda_0$, both $P(\lambda_0)$ and $\widehat{\mu}_{n_0}(\lambda_0)$ are nonzero, hence
\[
P(\lambda_0)\widehat{\mu}_{n_0}(\lambda_0)\neq 0.
\]
This directly contradicts equation \eqref{3.3}. Hence our initial assumption is false, which finishes the proof.
\end{proof}

\section{The Proof of Theorem \ref{th1.5} and Theorem \ref{th1.6}}
In this section, we specialize the general measure of \eqref{1.2} by taking $A_n = \rho^{-1}$ with $0<\rho<1$ and $D_n = D$ for all $n \ge 1$, where
\[
D = \{0,1,\dots,N_1-1\} \cup \{N_1+M,N_1+M+1,\dots,N_1+M+N_2-1\},
\]
with $N_1,N_2,M\in\mathbb N^*$. The corresponding infinite convolution measure reduces to the self-similar measure $\mu_{\rho^{-1},D}$. For $N_1\neq N_2$, we use Corollary \ref{co1.3} to show that spectrality requires $(N_1+N_2)\mid M$. We then compare the Fourier zero sets of the first two convolution factors and apply Corollary \ref{co1.2} to show that the integer expansion factor $p=\rho^{-1}$ must be divisible by $N_1+N_2$. We prove the sufficiency in Theorem \ref{th1.5} by constructing a Hadamard triple. Finally, we show that spectrality of $\mu_{\rho^{-1},D}$ implies that $D$ tiles $\mathbb Z$ by translations, as stated in Theorem \ref{th1.6}.

\begin{propo}\label{pro4.1}
Let $\mu_{\rho^{-1},D}$ be defined as above with $N_1\neq N_2$. If $\gcd(M,N_{1}+N_{2})=d_0$ with $1\leq d_0<N_{1}+N_{2}$, then $\mu_{\rho^{-1},D}$ is not a spectral measure.
\end{propo}
\begin{proof}
Set \(S=N_1+N_2\), \(q=\gcd(N_1,N_2)\), \(d_0=\gcd(M,N_1+N_2)\) and \(g=\gcd(N_1+M,\bigl|N_1 - N_2\bigr|)\). By Proposition \ref{pro2.5}, we have
\[
\mathcal{Z}(\widehat{\delta}_{D}) = X_{1}\cup X_2\cup X_3,
\]
where
\[
X_1 = \left\{ \frac{k}{q} + \mathbb{Z} \;\middle|\; k = 1, 2, \dots, q-1 \right\},
\]
\[
X_2 = \Bigl\{\frac{k}{d_0}+\mathbb{Z}\;\Big|\;k=1,2,\dots,d_0-1\Bigr\},\quad
X_3 = \Bigl\{\frac{2k+1}{2g}+\mathbb{Z}\;\Big|\;k=0,1,\dots,g-1\Bigr\},
\]
and \(X_3\neq\varnothing\) if and only if \(\frac{|N_1 - N_2|}{g}\) is even. Let $Z=\mathcal{Z}(m_{D})\tightpmod{\mathbb{Z}}$. Then
\[
\#Z \leq q-1+(d_0-1) + \varepsilon g,\quad \varepsilon =
\begin{cases}
1, & X_3\neq\varnothing,\\
0, & X_3=\varnothing.
\end{cases}
\]
Since $q=\gcd(N_1,N_2)$, we have $q\leq\min(N_1,N_2)$. Furthermore, as \(d_0<S\) and $d_0\mid S$, it follows that \(d_0\le \frac{S}{2}\). If \(X_3\neq\varnothing\), then $\frac{|N_1 - N_2|}{g}$ is even, hence $\frac{|N_1 - N_2|}{g}\geq 2$, so \(g\le \frac{\vert N_1-N_2\vert}{2}\).
Assume first that $N_1 > N_2$; the case $N_2>N_1$ is analogous. Then
\[
 \#Z\le \Bigl(N_2-1\Bigr)+\Bigl(\frac{N_1+N_2}{2}-1\Bigr) + \frac{N_1-N_2}{2}= S-2=\#D-2.
\]
By Corollary \ref{co1.3}, $\mu_{\rho^{-1},D}$ is not a spectral measure.
\end{proof}

Proposition \ref{pro4.1} shows that if $\mu_{\rho^{-1},D}$ is a spectral measure, then $d_0=S$, i.e., $(N_1+N_2)\mid M$. We next show that if $\mu_{\rho^{-1},D}$ is a spectral measure, then $\rho^{-1}$ must be a multiple of $N_1+N_2$.

\begin{propo}\label{pro4.2}
Let $\mu_{\rho^{-1},D}$ be defined as above with $N_1\neq N_2$.
If $\mu_{\rho^{-1},D}$ is a spectral measure, then $\rho^{-1}=p$ is divisible by $N_1+N_2$.
\end{propo}
\begin{proof}
Suppose $\mu_{\rho^{-1},D}$ is a spectral measure with spectrum $\Lambda$. By Proposition \ref{pro2.5} and Theorem \ref{th2.2}, $\rho^{-1}=p\in \mathbb{N}$.
Let $S=N_1+N_2$ and $d' = \gcd(p,S)$. We show $1\le d' < S$ cannot hold.

Assume for contradiction $1\le d' < S$. From Proposition \ref{pro4.1}, we have $(N_1+N_2)\mid M$. By Proposition \ref{pro2.5}, the zero set of $\widehat{\delta}_D$ satisfies $\mathcal Z(\widehat{\delta}_D)=X_1\cup X_2\cup X_3$, where
\[
X_1=\left\{\frac{k}{q}+\mathbb Z\;\bigg|\; k=1,2,\dots,q-1\right\},
\]
\[
X_2=\left\{\frac{k}{S}+\mathbb Z\;\bigg|\; k=1,2,\dots,S-1\right\},\quad
X_3=\left\{\frac{2k+1}{2g}+\mathbb Z\;\bigg|\; k=0,1,\dots,g-1\right\},
\]
and $X_3\neq\varnothing$ if and only if $\frac{|N_1 - N_2|}{g}$ is even. Since $q=\gcd(N_1,N_2)$, we have $q\mid S$, which implies $X_1\subset X_2$. Thus $\mathcal Z(\widehat{\delta}_D)=X_2\cup X_3$.

\medskip
\noindent\textbf{Claim.} \emph{Let
$
Z':=\bigl(\rho^2(p^2 X_2\setminus p X_2)\bigr)\tightpmod{\mathbb{Z}}.
$
Then
$
Z'=\left\{\frac{1}{d'},\frac{2}{d'},\dots,\frac{d'-1}{d'}\right\}.
$}
\medskip

In fact, let $S=d'S'$ and $p=p'd'$, then the set $X_2$  can be  rewritten in the following form:
$$
X_2=\Bigl(\frac{\mathbb{Z}\setminus d'\mathbb{Z}}{d'}\Bigr)\cup\Bigl(\frac{\mathbb{Z}\setminus S'\mathbb{Z}}{d'S'}\Bigr):=X_2^1\cup X_2^2.
$$
Since $\gcd(p',S')=1$, it is easy to verify that
$pX_2^2=p'\frac{\mathbb{Z}\setminus S'\mathbb{Z}}{S'}\subset\frac{\mathbb{Z}\setminus S'\mathbb{Z}}{S'}\subset X_2$ and $pX_2^1\subset\mathbb{Z}$. Noting that $\mathbb{Z}\cap X_2=\emptyset$, we obtain
$$
p^2 X_2\setminus p X_2=p(p X_2\setminus  X_2)=p^2X_2^1.
$$
Hence
$$
Z'=\bigl(\rho^2(p^2 X_2\setminus p X_2)\bigr)\tightpmod {\mathbb{Z}}=\bigl(\rho^2(p^2 X_2^1)\bigr)\tightpmod {\mathbb{Z}}=\left\{\frac{1}{d'},\frac{2}{d'},\dots,\frac{d'-1}{d'}\right\}.
$$

Define $Z:=Z'\cup \bigl(X_3 \tightpmod{\mathbb{Z}}\bigr)$. Observe that $\Bigl(\rho^{2}\bigl(p^{2}\mathcal Z(\widehat\delta_D)\setminus p\mathcal Z(\widehat\delta_D)\bigr)\Bigr)\tightpmod{\mathbb Z}\subset Z'\cup (X_3\tightpmod{\mathbb Z})=Z$.
Thus,
\[
\#\Bigl(\rho^{2}\bigl(p^2\mathcal{Z}(\widehat{\delta}_{D})\setminus p\mathcal{Z}(\widehat{\delta}_{D})\bigr)\tightpmod{\mathbb{Z}}\Bigr)\le\#Z \le (d'-1) + \varepsilon g
\]
with $\varepsilon=1$ if $X_3\neq\varnothing$ and $\varepsilon=0$ otherwise.

If $X_3\neq\varnothing$, then $\frac{| N_1-N_2|}{g}\ge 2$, i.e. $2g\le |N_1-N_2|\le S-2$. Thus we have $g\le \frac{S-2}{2}$. Since $d'$ is a proper positive divisor of $S$, $d'\le \frac{S}{2}$, hence $\#Z'=d'-1 \le \tfrac{S}{2}-1 = \tfrac{S-2}{2}$.
Combining both bounds,
\[
\#Z \le \frac{S-2}{2} + \frac{S-2}{2} = S-2=\#D-2.
\]
By Corollary \ref{co1.2}, $\mu_{\rho^{-1},D}$ is not a spectral measure, contradicting our assumption. Therefore our initial assumption $1\le d' < S$ fails, so $d'=S$, i.e. $(N_1+N_2)\mid p$.
\end{proof}

With all preliminary preparations complete, we now proceed to the proof of Theorem \ref{th1.5}.
\begin{proof}[Proof of Theorem \ref{th1.5}]
The necessity follows from Proposition \ref{pro4.1} and Proposition \ref{pro4.2}. We now proceed to prove sufficiency. Assume that \(S=N_1+N_2\) divides both \(M\) and \(p=\rho^{-1}\). Write \(p = S p'\) for some \(p'\in\mathbb N\). Since \(S\mid M\), the digit set
\[
D=\{0,1,\dots,N_1-1\}\cup\{N_1+M,N_1+M+1,\dots,N_1+M+N_2-1\}
\]
forms a complete residue system modulo \(S\).  Define
\[
L := \{0, p', 2p', \dots, (S-1)p'\}.
\]
It is easy to see that \( (p, D, L) \) is a Hadamard triple.
By Theorem \ref{th2.4}, the measure \( \mu_{p,D} = \mu_{\rho^{-1}, D} \) is a spectral measure. This completes the proof.
\end{proof}

From the necessity of Theorem \ref{th1.4} and Theorem \ref{th1.5}, Theorem \ref{th1.6} follows readily. The proof is given below.
\begin{proof}[Proof of Theorem \ref{th1.6}]
We split the discussion into cases corresponding to different forms of two-segment consecutive digit sets.

\noindent \textbf{Case 1:}
$N_1 \neq N_2$. Let $S = N_1 + N_2$. By the necessary condition in Theorem \ref{th1.5}, we have $S \mid M$. Write $M = \alpha S$ for some positive integer $\alpha$. Substituting this into the definition of $D$ yields,
\[
D = \{0,1,\dots,N_1-1\}\cup\{ N_1 + \alpha S,\, N_1 + \alpha S + 1,\dots,N_1 + \alpha S + N_2 -1\}.
\]
It is easy to see that $D$ forms a complete residue system modulo $S$. Take the translation set $C = S\mathbb{Z}$. By the basic property of complete residue systems,
\[
D \oplus C = \mathbb{Z},
\]
which implies $D$ tiles $\mathbb{Z}$ by translations.\par
\noindent \textbf{Case 2:} $N_1= N_2\geq 2$. Applying the necessary condition in Theorem \ref{th1.4} to our setting, then $N=N_1$ and $m=N_1+M$. Thus $N_1 \mid (N_1+M)$, i.e. $N_1\mid M$. Let $M = \beta N_1$ for some positive integer $\beta$. The digit set
\[
D = \{0,1,\dots,N_1-1\} \cup \{(\beta+1)N_1,\,\dots,(\beta+1)N_1+N_1-1\}.
\]
We may take the translation set $C=B\oplus K\mathbb{Z}$ where  $K=2(\beta+1)N_1$ and $B=\{0,N_1,2N_1,\dots,\beta N_1\}$. Then
\[
D\oplus C=\mathbb{Z}.
\]
\noindent \textbf{Case 3:} $N_1 = N_2=1$. This degenerate case yields the two-point digit set $D=\{0,M+1\}$. This case is covered by the work of Dai, He and Lau\cite{DHL2014}, where $\mu_{\rho^{-1},D}$ is shown to be spectral for every positive integer $M$ whenever $\rho^{-1}$ is even. Choose $C = B' \oplus K'\mathbb{Z}$, where $K' = 2(M + 1)$ and $B' = \{0,1,\dots,M\}$. It follows that
\[
D \oplus C = \mathbb{Z}.
\]
Combining the three cases, we conclude that if $\mu_{\rho^{-1},D}$ is a spectral measure, the digit set $D$ tiles $\mathbb{Z}$ by translations.
\end{proof}

\section{Examples}
In this section, we discuss several applications of Corollaries \ref{co1.2} and \ref{co1.3}. First, we present high-dimensional examples where the number of zeros of the mask polynomial $m_D(x)$ in
$[0,1)^s$ is bounded above by  $\#D - 2$.
Second, we apply our results to simplify the proofs of certain existing theorems.

\begin{exam}
Let $\mu_{A,D}$ be the self-affine measure defined by \eqref{1.3}, where $A\in M_2(\mathbb{R})$ is an expanding matrix and
\[
D=\left\{\binom{0}{0},\binom{1}{0},\binom{2}{0},\binom{0}{1},\binom{2}{1}\right\}.
\]
Then $\mu_{A,D}$ is not a spectral measure.
\end{exam}
\begin{proof}
The mask polynomial of $D$ is given by
\[
m_D(x)
=\frac{1}{5}\big(1+e^{-2\pi i x_1}+e^{-4\pi i x_1}+e^{-2\pi i x_2}+e^{-2\pi i(2x_1+x_2)}\big).
\]
Let \(u=e^{-2\pi i x_1}\) and \(v=e^{-2\pi i x_2}\) satisfy \(|u|=|v|=1\).  We then simplify the mask polynomial as
\[
m_D=\frac{1}{5}\big(1+u+u^{2}+v+u^2v\big).
\]
Suppose \(m_D=0\), which yields the equation
\[
1+u+u^{2}+v+u^2v=0.
\]
Rearranging terms yields
\[
v = -\frac{1+u+u^2}{1+u^2}, \quad 1+u^2\neq0.
\]
The condition $|u|=|v|=1$ implies $|1+u+u^2|=|1+u^2|$.
Write $u=e^{i\theta}$ with $\theta\in[0,2\pi)$. Computing squared moduli on both sides, we obtain
\[
3+4\cos\theta+2\cos2\theta = 2+2\cos2\theta,
\]
then $\cos\theta = -\frac{1}{4}$. This equation admits exactly two distinct solutions in $[0,2\pi)$, each corresponding to a unique zero of $m_D$ in $[0,1)^2$.
The degenerate case $1+u^2=0$ (i.e., $u=\pm i$) yields no additional zeros.

Hence the number of zeros of $m_D$ satisfies
$\#\bigl(\mathcal{Z}(m_D)\tightpmod{\mathbb{Z}^2}\bigr)=2 < \#D-2$ since $m_D$ is $\mathbb{Z}^2$- periodicity.
According to Corollary \ref{co1.3}, $\mu_{A,D}$ is not a spectral measure.
\end{proof}

Throughout the subsequent, define $e_j=(0,\dots,0,1,0,\dots,0)^{T}$ be the canonical vector in $\mathbb{R}^{s}$ with $1$ in the $j$th position for $j=1,2,\dots,s$.
\begin{exam}
Let $\mu_{A,D}$ be the self-affine measure defined by \eqref{1.3}, where $A\in M_{s}(\mathbb{R})$ is an expanding matrix and $2\le s\le 5$. Let $T_s$ be a set of $s-1$ distinct odd integers greater than $1$, and define
\[
D = \{0,e_1\} \cup \big\{\pm r e_1 \mid r \in T_s\big\} \cup \big\{\pm 2e_j \mid 2 \leq j \leq s\big\}.
\]
Then \(\mu_{A,D}\) is not a spectral measure.
\end{exam}

\begin{proof}
For each dimension $s$, the mask polynomial associated to $D$ can be written as
\begin{equation}\label{5.1}
m_D(x) = \frac{1}{\#D}\bigl(F(x_1) + 2\sum_{j=2}^s \cos(4\pi x_j)\bigr),
\end{equation}
where $F(x_1) = 1 + e^{-2\pi i x_1} + 2\sum_{r\in T_s}\cos(2\pi r x_1)$. The only term contributing a nonvanishing imaginary part in \eqref{5.1} is $e^{-2\pi i x_1}$. Then $m_D(x)=0$ enforces $\sin(2\pi x_1)=0$, hence
\[
x_1 = \frac{k}{2},\quad k\in\mathbb{Z}.
\]

If \(k\) is even, then \(x_1\in\mathbb{Z}\). Direct computation shows that
\[
F(x_1)+2\sum_{j=2}^s\cos(4\pi x_j)\geq2+2\cdot\#T_s-2(s-1)= 2>0.
\]
Therefore the mask polynomial admits no zeros in this regime.

If \(k\) is odd, then \(x_1\equiv \frac12\tightpmod{1}\). Substituting \(x_1\) yields  \(F(x_1)=-2(s-1)\), and the equation reduces to $-2(s-1)+2\sum_{j=2}^s\cos(4\pi x_j)=0$. Direct computation shows
\[
\sum_{j=2}^s\cos(4\pi x_j)=s-1.
\]
Since \(|\cos\theta|\le 1\) for all real \(\theta\), equality holds if and only if \(\cos(4\pi x_j)=1\) for all indices \(j\ge2\), i.e., \(x_j\in\{0,\tfrac12\}\tightpmod{1}\).

Therefore the zeros of $m_D(x)$ in $[0,1)^s$  is
\[
\left\{ \left( \frac{1}{2}, \frac{a_2}{2}, \frac{a_3}{2}, \dots, \frac{a_s}{2} \right)^T : a_j \in \{0, 1\} \right\},
\]
which has cardinality \(2^{s-1}\). We compute the size of the digit set:
\[
\#D = 2 + 2\#T_s + 2(s-1) = 4s - 2.
\]
For all $2 \leq s \leq 5$, the inequality
\[
\#\bigl(\mathcal{Z}(m_D)\tightpmod{\mathbb{Z}^s}\bigr) = 2^{s-1} \;\leq\; \#D - 2 = 4s - 4
\]
holds uniformly, so every admissible dimension satisfies the hypotheses of Corollary \ref{co1.3}. Consequently, $\mu_{A,D}$ is not a spectral measure.
\end{proof}

The preceding examples demonstrate that the hypothesis of Corollary \ref{co1.3} is rather mild. The following example is taken from \cite[Theorem 1.2]{CL23}. We present it here with a simplified proof. For any integer \(\ell\ge 2\), let
\[
E_\ell^s=\bigl\{\ell^{-1}(a_1,a_2,\dots,a_s)^T\in[0,1)^s:0\le a_1,\dots,a_s\le \ell-1\bigr\}\setminus\{0\}.
\]
\begin{exam}\label{ex5.3}
For $\ell \ge 2$ and $s \ge 1$, let $\mu_{A,D}$ be the self-affine measure defined by \eqref{1.3}, where $A \in M_s(\mathbb Z)$ is an expanding matrix, and $D \subset \mathbb Z^s$ is a finite digit set satisfying
\begin{equation}\label{5.2}
\mathcal Z(m_D)\tightpmod{\mathbb{Z}^s} = E_\ell^s.
\end{equation}
Then \( \mu_{A,D} \) is a spectral measure if and only if
\begin{equation}\label{5.3}
\#D = \ell^s \quad\text{and}\quad A \in M_s(\ell\mathbb Z).
\end{equation}
\end{exam}
\begin{proof}
First, we prove the sufficiency. Assume \( \#D = \ell^s \) and \( A \in M_s(\ell\mathbb Z) \). Define
\[
L := A^{T} E_\ell^s \cup \{0\} \subset \mathbb Z^s.
\]
Since \( \#L = \ell^s = \#D \) and \( \mathcal Z(m_D)\tightpmod{\mathbb{Z}^s} = E_\ell^s \), it is easy to check that \( (A, D, L) \) is a Hadamard triple. By Theorem \ref{th2.4}, \( \mu_{A,D} \) is a spectral measure.

For necessity, assume \(\mu_{A,D}\) is a spectral measure. By  \cite[Theorem 3.1]{WLD2023}, the zero-set condition \eqref{5.2} implies $\#D=\ell^s t$ for some $t\in\mathbb{N}^{*}$. If $t>1$, then
\[
\#\bigl(\mathcal{Z}(m_D)\tightpmod{\mathbb{Z}^s}\bigr)=\ell^s-1<\ell^st-2=\#D-2,
\]
so Corollary \ref{co1.3} implies that $\mu_{A,D}$ is not a spectral measure, a contradiction. Thus $t=1$ and \(\#D = \ell^s\).

It remains to prove that \(A \in M_s(\ell\mathbb Z)\). Suppose, for contradiction, that there exists an element \(a_{i_0j_0}\) of \(A\) such that \(\ell \nmid a_{i_0j_0}\). Let \( e_{i_0} \in \mathbb R^s \) be the \( i_0 \)-th standard basis vector, and set
\[
x := \frac{e_{i_0}}{\ell} \in E_\ell^s.
\]
By \eqref{5.2}, \( x \in \mathcal Z(m_D) \). A direct computation gives
\[
A^T x = \frac{1}{\ell} (a_{i_0 1}, a_{i_0 2}, \dots, a_{i_0 s})^T.
\]
Since \( a_{i_0 j_0} \) is not divisible by \( \ell \), we have \( A^T x \notin \mathbb Z^s \).
Recalling that $\mathcal{Z}(m_D)= E_\ell^s+\mathbb{Z}^s$, it follows that
$$
A^T(x+\mathbb{Z}^s)\subset \mathcal{Z}(m_D).
$$
Consequently,
\[
(A^T)^2 (x+\mathbb{Z}^s) = A^T (A^T (x+\mathbb{Z}^s)) \subset A^T \mathcal Z(m_D),
\]
which implies
\begin{equation}\label{5.4}
(x+\mathbb{Z}^s) \cap(A^T)^{-2} \big( (A^T)^2 \mathcal Z(m_D) \setminus A^T \mathcal Z(m_D) \big)=\emptyset.
\end{equation}
From \eqref{5.4} we obtain
$$
 B:=(A^T)^{-2} \big( (A^T)^2 \mathcal Z(m_D) \setminus A^T \mathcal Z(m_D) \big) \tightpmod{\mathbb{Z}^s}\subset E_\ell^s\setminus\{x\},
$$
and hence
$$
\#(B) \le \ell^s - 2 = \#D - 2.
$$
By Corollary \ref{co1.2}, $\mu_{A,D}$ is not a spectral measure, contradicting our assumption. Thus every entry of $A$ is divisible by $\ell$, and hence $A\in M_s(\ell\mathbb Z)$.
\end{proof}

\begin{re}
(i)\ Taking \( s=2 \) and \( \ell=2 \) recovers the classical planar example with the four-element digit set
\[
D = \left\{ \binom{0}{0}, \binom{1}{0}, \binom{0}{1}, \binom{-1}{- 1} \right\}.
\]
Since \( \mathcal Z(m_D)\tightpmod{\mathbb{Z}^2} = E_2^2 \) and \( \#D = 4 = 2^2 \), Example \ref{ex5.3} yields that
\[
\mu_{A,D} \text{ is a spectral measure} \iff A \in M_2(2\mathbb Z).
\]
(ii)\ The one-dimensional consecutive digit set case is a special case of Example \ref{ex5.3}. Taking \( \ell = N \), \( s = 1 \), and \( D = \{0,1,\dots,N-1\} \), we have
\[
\mathcal{Z}(m_D) \tightpmod{\mathbb{Z}} = E_N^1
\]
and \( \#D = N = \ell^s \). For a general real \(\rho \in (0,1)\), Theorem \ref{th2.2} first implies \(\rho^{-1} \in \mathbb{N}\). Consequently, Example \ref{ex5.3} yields that \(\mu_{\rho^{-1},D}\) is a spectral measure if and only if $N \mid \rho^{-1}$.
\end{re}

\end{document}